\documentclass[9pt,reqno]{amsart}

\usepackage{amsmath, amsfonts, amssymb, latexsym, amsthm}
\usepackage[pagewise]{lineno}
\usepackage{amsmath, amsfonts, amssymb, latexsym}
\usepackage[numbers,sort&compress]{natbib}
\usepackage{mathrsfs}
\usepackage{hyperref}
\usepackage{xcolor}
\hypersetup{hidelinks,
	colorlinks=true,
	allcolors=black,
	pdfstartview=Fit,
	breaklinks=true
}

\everymath{\displaystyle}

\newtheorem{theorem}{Theorem}
\theoremstyle{plain}

\newtheorem{lemma}[theorem]{Lemma}
\newtheorem{definition}[theorem]{Definition}
\newtheorem{assumption}[theorem]{Assumption}

\newtheorem{remark}[theorem]{Remark}

\numberwithin{equation}{section}
\numberwithin{theorem}{section}

\begin{document}
	\title
	{On the Fundamental Gap of Sturm--Liouville Operators with Interior Degeneracy}\thanks{ This work was supported by the National Natural Science Foundation of China (Grant No.~12601863) and the 2026
		Research Project of Changsha Institute of Technology
		(Grant No.~2026ccsutktky27).}
	
	\author{\sffamily Wei Zhao$^{1}$, Yuanhang Liu$^{2}$, Weijia Wu$^{3,*}$, Donghui Yang$^4$   \\
		{\sffamily\small $^1$ School of Software Engineering, Changsha Institute of Technology, Changsha 410200, China. }\\
		{\sffamily\small $^2$ School of Mathematics and Statistics, Zhaoqing University, Guangdong 526061, China. }\\
		{\sffamily\small $^3$ School of Mathematics and Physics, North China Electric Power University, Beijing 102206, China. }\\
		{\sffamily\small $^4$ School of Mathematics and Statistics, Central South University, Changsha 410083, China. }\\
	}
	\thanks{Corresponding author: weijiawu@yeah.net }
	
	\email{weijiawu@yeah.net}
	
	\keywords{Sturm--Liouville operator, interior degeneracy, minimum fundamental gap, optimal potential}
	\subjclass[2020]{34B24, 34L15, 34L05}
	
	\begin{abstract}
		
		This paper studies the minimum fundamental gap of degenerate
		Sturm--Liouville operators under Dirichlet boundary conditions,
		extending the results for degeneracy at an endpoint to the
		case of degeneracy at an interior point.
		We split the interval at this point and prove a compact
		embedding on each half-interval. It follows that the
		associated weighted Sobolev space is compactly embedded
		in $L^2(-1,1)$.
		Using this compact embedding, we prove the existence of
		the optimal potential and characterize it by the derivative
		formula of the fundamental gap.
	\end{abstract}
	\maketitle
	
	\pagestyle{myheadings}
	\thispagestyle{plain}
	\markboth{FUNDAMENTAL GAP OF STURM--LIOUVILLE OPERATORS}{WEI ZHAO, YUANHANG LIU, WEIJIA WU AND DONGHUI YANG}
	
	\section{Introduction}
	The fundamental gap, defined as the difference between the first two eigenvalues of a differential operator, plays a significant role in both physics and mathematics. In quantum mechanics, the eigenvalues correspond to the energy levels of a system, and the fundamental gap represents the minimal energy required for a transition from the ground state to the first excited state, thereby serving as a crucial indicator of the system's stability (see   \cite{Andrews2011}). Mathematically, the fundamental gap is crucial for analyzing the spectral properties of operators and controlling the convergence rate of numerical methods (see \cite{Ashbaugh2006}).
	
	An early contribution to the study of the fundamental gap
was made in \cite{Van1983}. It was observed there that,
for many convex domains, the fundamental gap of the
operator $(-{1}/{2})\Delta$ with Dirichlet boundary
conditions is bounded below by $3\pi^2/(2d^2)$,
where $d$ denotes the diameter of the domain.
    % The study of the fundamental gap started with the early work in \cite{Van1983}, which suggested that the fundamental gap of the operator $(-{1}/{2})\Delta$ on a convex domain is bounded below by $3\pi^2/(2d^2)$, where $d$ is the diameter of the domain.
	Subsequent works deal with Schrödinger operators and related problems (see, e.g., \cite{Abramovich1991,Andrews2011,Ashbaugh1989,Jarret2014,Karaa1998,Singer1985}). For instance, for the Schr\"odinger operators on smooth bounded convex domains with nonnegative convex smooth potentials, \mbox{\cite{Singer1985}} established a lower bound of $\pi^{2}/4d^{2}$ for the gap between the first two eigenvalues. In \cite{Ashbaugh1989}, the lower bound $3\pi^2/d^2$ was established for one-dimensional Schrödinger operators with symmetric single-well potentials, while the same bound was proved in \cite{Andrews2011} for weakly convex potentials on bounded convex domains with Dirichlet boundary conditions. Furthermore, related estimates for path and hypercube graphs were obtained in \cite{Jarret2014}.
	
	Sturm-Liouville operators play a fundamental role in modeling wave propagation, heat conduction, and quantum energy states. Therefore, the gaps between their eigenvalues under various boundary conditions have attracted considerable attention (see, e.g., \cite{Ahrami2026,Allali2022,Cheng2010,Horvath2003}).  Specifically, single-well potentials under Dirichlet and Neumann boundary conditions were considered in \cite{Cheng2010,Horvath2003}, while separated self-adjoint boundary conditions at the endpoints were studied in \cite{Allali2022}.More recently, \cite{Ahrami2026} characterized the minimizers of the fundamental gap for Sturm--Liouville operators with single-well potentials.  These classical results rely on the assumption of strict ellipticity.

	However, in various applications, the coefficients of elliptic
    operators may degenerate, leading to a loss of uniform
    ellipticity (see~\cite{Cavalheiro2008}). Consequently,
    classical methods based on uniform ellipticity may no longer
    be directly applicable, making it necessary to develop alternative approaches.
	Current research on degenerate problems primarily focuses on cases of boundary degeneracy, where strict ellipticity is lost only on the boundary of a domain (see \mbox{\cite{Sun2022,Sun2025}}).
	This type of research can utilize boundary conditions, trace theory, and weighted Sobolev space structures to address problems such as loss of regularity caused by degeneracy. There is a significant difference in analytical methods between boundary and interior degeneracy. Interior degeneracy occurs inside the domain, so boundary conditions cannot be used directly to obtain energy estimates and establish compact embeddings, and its spectral analysis is often more complex than that of boundary degeneracy.
	
	Although some works have addressed problems with interior degeneracy (see, for example, \cite{FragnelliMugnai2013,Wu2026b}), they focus mainly on observability and controllability  rather than on the fundamental gap studied in this paper. Here, we directly deal with the loss of regularity induced by interior degeneracy, introducing a suitable weighted Sobolev space and considering the restrictions to the intervals on either side of the degenerate point. We thus obtain the desired compact embedding and characterize the optimal potential that minimizes the fundamental gap.
	
	This paper concerns the fundamental gap  for Sturm--Liouville operators with Dirichlet boundary conditions
	\begin{equation}\label{03.24.1}
		\begin{cases}
			-(h(x)u')' + V(x)u =\lambda u, \quad &\mbox{in } \Omega, \\
			u=0, &\mbox{on } \partial \Omega,
		\end{cases}
	\end{equation}
	where $\Omega=(-1,1)$, and the function $h(x)$ is degenerate at the point $x=0$, satisfying $h(0)=0$, and $h(x) > 0$ for $x \in [-1,0)\cup (0,1]$.
	
	We impose the following assumptions throughout this paper:
	\begin{assumption}\label{H}
		The coefficient $h(x)$ satisfies
		$$h\in C[-1,1],\quad h|_{[-1,0)}\in C^1[-1,0),\quad h|_{(0,1]}\in C^1(0,1], $$
		and satisfies
		$$h^{-\frac{1}{2}}(x) \in L^{2}(-1,1).$$
	\end{assumption}
	\begin{assumption}\label{V}
		The potential function $V(x)$ belongs to the admissible set $\mathcal{V}$ defined by
		$$\mathcal{V} = \left\{ V(x) \in L^{\infty}(-1,1) \;\middle|\; d \le V(x) \le D \text{ a.e. in } (-1,1) \right\},$$
		where $0<d<D$ are fixed.
	\end{assumption}
	Moreover, denote
	\begin{equation*}
		Lu=-(h(x)u')' + V(x)u.
	\end{equation*}
	Let $\lambda_1(V)$ and $\lambda_2(V)$ denote the first two
	eigenvalues of \eqref{03.24.1}.
	The aim of this paper is to find $V_0\in\mathcal V$
	such that
	\begin{equation*}
		\Gamma(V_0)=\inf_{V\in\mathcal V}\Gamma(V),
	\end{equation*} 
	and characterize the optimal potential, where $\Gamma(V)=\lambda_{2}(V)-\lambda_{1}(V)$ for $V \in \mathcal{V}$ satisfying Assumption \ref{V}.
	\begin{remark}
		The roles of the assumptions are as follows. Assumption \ref{H} ensures the existence of a discrete spectrum under interior degeneracy. In Lemma \ref{theorem3.3} and Theorem \ref{theorem3.4}, Assumption \ref{H} ensures uniform boundedness and equicontinuity of bounded sequences in $\mathcal H_{h,0}$. This enables the application of the Arzelà–Ascoli theorem to prove compact embedding. Assumption \ref{V} guarantees the weak-* compactness of the admissible set $\mathcal{V}$. This property is essential for proving the existence of a minimal potential in Section 5.
	\end{remark}
	
	The primary contributions of this work are summarized as follows.  First, since the classical Sobolev framework is not suitable for the degenerate setting, we introduce a weighted Sobolev space $\mathcal{H}_{h,0}$, which is defined in Section 2. To resolve the difficulties posed by the interior degeneracy, we consider the restrictions of its elements to $(-1,0)$ and $(0,1)$. By establishing the compact embedding for each of the two spaces of restrictions, we prove the compact embedding of the weighted Sobolev space $\mathcal{H}_{h,0}$ into the square-integrable space $L^2(-1,1)$. This result establishes the existence of a discrete spectrum for the interiorly degenerate operator. Second, regarding the optimization problem, we prove the existence of a minimizer of the fundamental gap over the bounded admissible set $\mathcal{V}$. Furthermore, we introduce a perturbed potential function, derive the derivative of the fundamental gap, and use it to prove that the optimal potential attains almost everywhere either its lower bound $d$ or upper bound $D$, with the switching determined by the sign of the difference of the squares of the first two eigenfunctions.
	
	The paper is organized as follows. In Section 2, we introduce the weak solution space of the degenerate Sturm--Liouville operator. Section 3 is devoted to the compact embedding from the solution space into the space of square-integrable functions, which is crucial for the analysis of the spectral problem of the operator. In Section 4, we investigate the existence and characterization of eigenvalues. Finally, in Section 5, we establish the existence of a minimizer for the fundamental gap, derive the formula for the derivative of the gap, and characterize the optimal potential.
	
	\section{Solution Space}
	
	This section is devoted to constructing the weak solution space for the degenerate Sturm--Liouville problem. Since $h$ vanishes at an interior point, we introduce the weighted space $\mathcal{H}_{h,0}$ and establish its properties using methods from \cite{Evans2022,Gilbarg1977,Kufner1984,Otani1988,Stuart2016,ziemer1983}.

	We consider the following boundary value problem:
	\begin{equation}\label{equation1.2}
		\begin{cases}
			-(h(x)u')' + V(x)u = f(x), & x \in (-1,1),\\
			u = 0, & x \in \{-1,1\},
		\end{cases}
	\end{equation}
	where $f \in L^{2}(-1,1)$, and the coefficients $h$ and $V$ satisfy Assumptions \ref{H} and \ref{V}.
	
	We introduce the function space
	\begin{equation}\label{equation2.2}
		\begin{aligned}
			\mathcal{H}_{h}
			= \big\{
			u \in L^{2}(-1,1) \;\big|\;&
			u \text{ is absolutely continuous on } [-1,1],\\
			&\sqrt{h}\,u' \in L^{2}(-1,1)
			\big\}.
		\end{aligned}
	\end{equation}
	Here and below $u'$ denotes the weak derivative on the whole interval.
	For $u,v \in \mathcal{H}_{h}$, we define the inner product
	\begin{equation}
		(u,v)_{\mathcal{H}_{h}} = \int_{-1}^{1}hu'v'\,dx + \int_{-1}^{1}uv\,dx,
		\label{equation2.3}
	\end{equation}
	and the norm
	\begin{equation}
		\| u\|_{\mathcal{H}_{h}}
		= \left( (u,u)_{\mathcal{H}_{h}} \right)^{\frac{1}{2}}
		= \left( \int_{-1}^{1}h |u'|^2\,dx+\int_{-1}^{1}|u|^2\,dx \right)^{\frac{1}{2}}.
		\label{equation2.4}
	\end{equation}
	
	Before presenting our main spectral results, we first establish some technical lemmas. 
	
	The following lemma is an immediate consequence of
	\cite[Theorem~1.3]{Kufner1984}.
	
	\begin{lemma}\label{wanbei}
		Let
		\begin{equation*}
			L^{2}((-1,1),h)
			=
			\left\{
			u:(-1,1)\to\mathbb{R} \text{ measurable }\;\middle|\; h^{\frac12}u\in L^{2}(-1,1)
			\right\}.
		\end{equation*}
		Then, the space $L^{2}((-1,1),h)$ is a Banach space with respect to the norm
		\begin{equation*}
			\| u \|_{L^{2}((-1,1),h)} = \| h^{\frac{1}{2}}u \|_{L^{2}(-1,1)}.
		\end{equation*}
	\end{lemma}

	\begin{lemma}\label{lemma2.2}
		The space $(\mathcal{H}_{h},(\cdot,\cdot)_{\mathcal{H}_{h}})$ is a Hilbert space, where the space $\mathcal{H}_{h}$ and the inner product $(\cdot,\cdot)_{\mathcal{H}_{h}}$ are defined by \eqref{equation2.2} and \eqref{equation2.3}  respectively.
	\end{lemma}
	
	\begin{proof}
		By the definition of the inner product $(\cdot,\cdot)_{\mathcal{H}_{h}}$ and the norm $\| \cdot \|_{\mathcal{H}_{h}}$ given by \eqref{equation2.3} and \eqref{equation2.4} respectively, we can easily verify that $(\mathcal{H}_{h},(\cdot,\cdot)_{\mathcal{H}_{h}})$ is an inner product space.
		
		Now let $ \{\psi_{n}\}_{n \in \mathbb{N_+}}$ be a Cauchy sequence in $\mathcal{H}_{h}$. Then for any $\epsilon>0$, there exists $N \in \mathbb{N_+}$ such that for any positive integers $m,n>N$, we have
		\begin{equation}
			\Vert \psi_{m} - \psi_{n}\Vert_{\mathcal{H}_{h}}^{2}
			= \Vert \psi_{m} - \psi_{n}\Vert_{L^{2}(-1,1)}^{2}
			+\Vert h^{\frac{1}{2}}\psi_{m}' - h^{\frac{1}{2}}\psi_{n}'\Vert_{L^{2}(-1,1)}^{2} < \epsilon.
			\label{equation2.5}
		\end{equation}
		To prove the lemma, we need to show that the sequence $\{\psi_{n}\}_{n \in \mathbb{N_+}}$ converges in $\mathcal{H}_{h}$ with respect to the norm $\|\cdot\|_{\mathcal{H}_{h}}$. 
		Put $g=\sqrt h$. By \eqref{equation2.5},
		Lemma~\ref{wanbei} and the completeness of $L^2(-1,1)$,
		there exist $v\in L^2(-1,1)$ and
		$w\in L^2((-1,1),h)$ such that
		\begin{equation}
			\psi_{n} \rightarrow v \ \mbox{in} \ L^{2}(-1,1)
			\quad \mbox{and} \quad
			\psi_{n}' \rightarrow w \ \mbox{in} \ L^{2}((-1,1),h).
			\label{equation2.6}
		\end{equation}
		Based on \eqref{equation2.6} and the fact that $h^{-\frac{1}{2}} \in L^{2}(-1,1)$, for any $\phi \in C_{c}^{\infty}(-1,1)$, we have
		\begin{equation}\label{03.30.1}
			\begin{split}
				\left|\int_{-1}^{1}(\psi'_{n}-w)\phi \, dx\right|
				&\le \int_{-1}^{1}|\psi'_{n}-w||\phi| \, dx
				\le C \int_{-1}^{1}|\psi'_{n}-w|\,dx\\
				&\le C\int_{-1}^{1}h^{-\frac{1}{2}}h^{\frac{1}{2}}|\psi'_{n}-w|\,dx\\
				&\le C \Vert h^{-\frac{1}{2}} \Vert_{L^{2}(-1,1)} \Vert \psi'_{n}-w \Vert_{L^{2}((-1,1),h)} \rightarrow 0,
			\end{split}
		\end{equation}
		where $C>0$ is a constant depending on $\phi$. By \eqref{equation2.6} and \eqref{03.30.1}, for any $\phi \in C_{c}^{\infty}(-1,1)$, it follows that
		\begin{equation*}
			\int_{-1}^{1}w\phi \, dx
			=\lim\limits_{n\rightarrow +\infty}\int_{-1}^{1}\psi'_{n}\phi \, dx
			=-\lim\limits_{n\rightarrow +\infty}\int_{-1}^{1}\psi_{n}\phi' \, dx
			=-\int_{-1}^{1}v\phi' \, dx.
		\end{equation*}
		Thus, in the sense of distributions, we deduce that
		\begin{equation}
			v'= w \quad \mbox{on } (-1,1).
			\label{equation2.10}
		\end{equation}
		Since $\|w\|_{L^{1}(-1,1)}
		\leq \|h^{-1/2}\|_{L^{2}(-1,1)}
		\|h^{1/2}w\|_{L^{2}(-1,1)}$,
		it follows that $v\in W^{1,1}(-1,1)$ and hence
		$v\in\mathcal{H}_{h}$. We have
		$$ \psi_{n} \rightarrow v \quad \mbox{and} \quad g\psi_{n}' \rightarrow gv' \quad \mbox{in } L^{2}(-1,1).$$
		Consequently, the sequence $\{\psi_{n}\}_{n \in \mathbb{N_+}}$ converges in $\mathcal{H}_{h}$.
	\end{proof}
	
	\begin{lemma}\label{lemma2.3}
		If $u \in \mathcal{H}_{h}$, then $u\in C[-1,1]$ and, for $0<\theta<1$, $u\in C^{0,1/2}[-1,-\theta]$ and $u\in C^{0,1/2}[\theta,1]$.
		The space $\mathcal{H}_{h}$ is continuously embedded in $C[-1,1]$.
	\end{lemma}
	
	\begin{proof}
		Let $u \in \mathcal{H}_{h}$. By the Cauchy--Schwarz inequality,
		\[
		\|u'\|_{L^1(-1,1)}
		\leq \|h^{-1/2}\|_{L^2(-1,1)}\,\|\sqrt h\,u'\|_{L^2(-1,1)}.
		\]
		Thus $\mathcal H_h$ is continuously embedded in $W^{1,1}(-1,1)$ and hence in $C[-1,1]$. We define $u_{a}:=u|_{(-1,0)}$ and $u_{b}:=u|_{(0,1)}$. For a fixed $\theta \in (0,1)$, since $h$ is continuous and positive on $[-1,-\theta]\cup[\theta,1]$, there exist two constants $C_{1},C_{2}> 0 $ such that
		$$ \inf\limits_{x \in [-1,-\theta]}h^{\frac{1}{2}}(x)=C_{1},\quad \inf\limits_{x \in [\theta,1]}h^{\frac{1}{2}}(x)=C_{2}.$$
		Note that
		$$
		C_{1}\Vert u_{a}' \Vert_{L^2(-1,-\theta)}
		\le \Vert h^{\frac{1}{2}} u_{a}'\Vert_{L^2(-1,-\theta)}  < \infty,
		\quad
		C_{2}\Vert u_{b}' \Vert_{L^2(\theta,1)}
		\le \Vert h^{\frac{1}{2}}u_{b}'\Vert_{L^2(\theta,1)} < \infty.
		$$
		Therefore, we have $u_{a} \in H^{1}(-1,-\theta)$ and $u_{b} \in H^{1}(\theta,1)$. This, together with the classical Sobolev Embedding Theorem (see \cite{Evans2022}), yields $u\in C^{0,1/2}[-1,-\theta]$ and $u\in C^{0,1/2}[\theta,1]$.
	\end{proof}
	
	\begin{lemma}\label{lemma.2.4}
		The relationship between $H^{1}(-1,1)$ and $\mathcal{H}_{h}$ is as follows:
		$$H^{1}(-1,1) \subsetneq \mathcal{H}_{h}.$$
	\end{lemma}
	
	\begin{proof}
		Firstly, by the definition of the space $\mathcal{H}_{h}$, we have $H^{1}(-1,1) \subset \mathcal{H}_{h}$. To show that $H^{1}(-1,1) \subsetneq \mathcal{H}_{h}$, we choose a sequence of pairwise disjoint open intervals
		$J_n\subset(0,1)$ such that
		\[
		\sup_{x\in J_n}h(x)\leq 2^{-n}.
		\]
		This is possible since $h\in C[-1,1]$ and $h(0)=0$.
		Put
		\[
		g=\sum_{n=1}^{\infty}|J_n|^{-1/2}\mathbf{1}_{J_n}.
		\]
		Then
		\[
		\int_{-1}^{1}h(x)|g(x)|^2\,dx
		=\sum_{n=1}^{\infty}\frac{1}{|J_n|}
		\int_{J_n}h(x)\,dx
		\leq\sum_{n=1}^{\infty}2^{-n}<\infty,
		\]
		whereas
		\[
		\int_{-1}^{1}|g(x)|^2\,dx
		=\sum_{n=1}^{\infty}1=\infty.
		\]
		As in the proof of Lemma~\ref{lemma2.3},
		we have $g\in L^1(-1,1)$. Hence the function
		\[
		u(x)=\int_0^x g(s)\,ds
		\]
		belongs to $\mathcal{H}_{h}$ but not to $H^1(-1,1)$. For example, take $h(x)=|x|^\alpha$ for $0<\alpha<1$ and $x \in [-1,1]$. Consider the function
		$$
		u(x) = \begin{cases}
			\sqrt{x}, & x \in [0,1],\\
			\sqrt{-x}, & x \in [-1,0].
		\end{cases}
		$$
		It can be shown that $u \in \mathcal{H}_{h}$, but $u \notin H^{1}(-1,1)$.
	\end{proof}
	
	By Lemma \ref{lemma2.3}, for any $u \in \mathcal{H}_{h}$, we have
	\begin{equation*}
		u(-1):=\lim_{x \to -1^+}u(x) < \infty,
		\qquad
		u(1):=\lim_{x \to 1^-}u(x) < \infty.
	\end{equation*}

	The space $\mathcal{H}_{h,0}$ is defined by
	$$
	\mathcal{H}_{h,0}:=\{
	u \in \mathcal{H}_{h}\mid u(-1)=u(1)=0
	\},
	$$
	where
	$$
	u(-1)= \lim_{x \rightarrow -1^{+}}u(x), \qquad
	u(1)= \lim_{x \rightarrow 1^{-}}u(x).
	$$
	
	\begin{lemma}
		The space $(\mathcal{H}_{h,0},(\cdot,\cdot)_{\mathcal{H}_{h,0}})$ is a Hilbert space, where
		$$
		(u,v)_{\mathcal{H}_{h,0}} = \int_{-1}^{1}hu'v'\,dx + \int_{-1}^{1}uv\,dx
		$$
		for $u,v \in \mathcal{H}_{h,0}$.
	\end{lemma}
	
	\begin{proof}
		Let $\{u_{k}\}_{k \in \mathbb{N_+}} \subset \mathcal{H}_{h,0}$ be a Cauchy sequence. Then $\{u_{k}\}_{k \in \mathbb{N_+}}$ is a Cauchy sequence in $ \mathcal{H}_{h} $. We know from Lemma \ref{lemma2.2} that $(\mathcal{H}_{h},(\cdot,\cdot)_{\mathcal{H}_{h}})$ is a Hilbert space, which means there exists $v \in \mathcal{H}_{h}$ such that
		$$u_{k} \rightarrow v ~ \text{in} ~ \mathcal{H}_{h}.$$
		By Lemma~\ref{lemma2.3}, $u_k\to v$ uniformly on $[-1,1]$. Hence
		$$ v(-1)= \lim_{k\to\infty}u_k(-1)=0,   $$
		and
		$$v(1)= \lim_{k\to\infty}u_k(1) = 0.
		$$
		Therefore, the function $ v \in \mathcal{H}_{h,0}$.
	\end{proof}
	
	The bilinear form $a(u,v)$ is defined by
	$$ a(u,v) = \int_{-1}^{1}hu'v'\,dx + \int_{-1}^{1}Vuv\,dx $$
	for $u, v \in \mathcal{H}_{h}$.
	
	We are now in a position to define the notion of weak solution.
	\begin{definition}\label{definition2.2}
		A function $u\in \mathcal H_{h,0}$ is called a weak solution of problem \eqref{equation1.2} if
		\[
		a(u,v)=(f,v)_{L^2(-1,1)}
		\qquad \text{for all } v\in \mathcal H_{h,0},
		\]
		where $f\in L^2(-1,1)$.
	\end{definition}
	
	\begin{theorem}\label{theorem2.7}
		Let $f \in L^{2}(-1,1)$. Then problem \eqref{equation1.2} has a unique weak solution in the space $\mathcal{H}_{h,0}$.
	\end{theorem}
	
	\begin{proof}
		It is easily verified that the mapping $a(\cdot,\cdot)$ is bilinear. On the one hand, by Assumptions \ref{H} and \ref{V}, for any $u$, $v \in \mathcal{H}_{h,0}$, we have
		\begin{align*}
			|a(u,v)|
			&= \Bigl|\int_{-1}^{1}hu'v'\,dx + \int_{-1}^{1}Vuv\,dx\Bigr|\\
			&\le \Vert h^{\frac{1}{2}}u' \Vert_{L^{2}(-1,1)}\Vert h^{\frac{1}{2}}v' \Vert_{L^{2}(-1,1)}
			+ D\Vert u \Vert_{L^{2}(-1,1)}\Vert v \Vert_{L^{2}(-1,1)}\\
			&\le C\left( \Vert h^{\frac{1}{2}}u'\Vert^{2}_{L^{2}(-1,1)}+\Vert u\Vert^{2}_{L^{2}(-1,1)}\right)^{\frac{1}{2}}
			\left(\Vert h^{\frac{1}{2}}v'\Vert^{2}_{L^{2}(-1,1)}+\Vert v\Vert^{2}_{L^{2}(-1,1)}\right)^{\frac{1}{2}}\\
			&= C \Vert u \Vert_{\mathcal{H}_{h,0}}\Vert v \Vert_{\mathcal{H}_{h,0}},
		\end{align*}
		where here and below $C>0$ denotes a generic positive constant.
		
		On the other hand, we have
		\begin{align*}
			a(u,u)
			&= \int_{-1}^{1}h(u')^{2}\,dx + \int_{-1}^{1}V u^{2}\,dx\\
			&\ge \int_{-1}^{1}h(u')^{2}\,dx + \int_{-1}^{1}d\,u^{2}\,dx
			\ge \min\{1, d\} \Vert u \Vert_{\mathcal{H}_{h,0}}^{2}.
		\end{align*}
		
		Moreover, define a linear functional $F:\mathcal{H}_{h,0} \to \mathbb{R}$ by
		\[
		F(w):=(f,w)_{L^{2}(-1,1)}.
		\]
		For any $ w \in \mathcal{H}_{h,0}$, we have
		\[
		|F(w)| = |(f,w)_{L^{2}(-1,1)}|
		\le \Vert f \Vert_{L^{2}(-1,1)} \Vert w \Vert_{L^{2}(-1,1)}
		\le \Vert f \Vert_{L^{2}(-1,1)} \Vert w \Vert_{\mathcal{H}_{h,0}}.
		\]
		This implies that $F$ is a bounded linear functional on $\mathcal{H}_{h,0}$.
		
		Therefore, by the Lax--Milgram Theorem, problem \eqref{equation1.2} has a unique weak solution in $\mathcal{H}_{h,0}$.
	\end{proof}
	
	\section{Compact Embedding}
	In this section, we prove the compact embedding of
	$\mathcal{H}_{h,0}$ into $L^2(-1,1)$.
	We divide the interval $(-1,1)$ at $x=0$ and consider
	the two spaces $\mathcal{H}_{h,0}^-$ and
	$\mathcal{H}_{h,0}^+$ defined on the subintervals
	$I_-:=(-1,0)$ and $I_+:=(0,1)$, respectively.
	The compactness of the global embedding
	$\mathcal{H}_{h,0}\hookrightarrow L^2(-1,1)$
	is then deduced from that of the corresponding
	embeddings on $I_-$ and $I_+$.
	
	To this end, we first recall from Lemma \ref{lemma2.3} that for any $u \in \mathcal{H}_{h,0}$, the following conditions hold:
	$$u(-1)= \lim_{x \rightarrow -1^{+}}u(x)  < \infty,$$
	and
	$$u(1)= \lim_{x \rightarrow 1^{-}}u(x)
	< \infty.$$
	
	Accordingly, we define the weighted space on $I_-$ by
	\begin{equation*}
		\mathcal{H}_{h,0}^{-}
		=
		\left\{
		u \in W^{1,1}(I_-)
		\;\middle|\;
		h^{\frac{1}{2}}u' \in L^{2}(I_-), \ \ u(-1) = 0
		\right\},
	\end{equation*}
	and the weighted space on $I_+$ by
	\begin{equation*}
		\mathcal{H}_{h,0}^{+}
		=
		\left\{
		u \in W^{1,1}(I_+)
		\;\middle|\;
		h^{\frac{1}{2}}u' \in L^{2}(I_+), \ \ u(1) = 0
		\right\}.
	\end{equation*}
	The spaces $\mathcal{H}_{h,0}^{-}$ and $\mathcal{H}_{h,0}^{+}$ are equipped with the inner products
	\begin{equation*}
		(u,v)_{\mathcal{H}_{h,0}^{-}} = \int_{I_-} hu'v'\,dx + \int_{I_-} uv\,dx,
	\end{equation*}
	and
	\begin{equation*}
		(u,v)_{\mathcal{H}_{h,0}^{+}} = \int_{I_+} hu'v'\,dx + \int_{I_+} uv\,dx,
	\end{equation*}
	which induce the associated norms
	\begin{equation*}
		\| u\|_{\mathcal{H}_{h,0}^{-}} = \left( \int_{I_-} h(u')^2\,dx + \int_{I_-} u^2\,dx \right)^{\frac{1}{2}},
	\end{equation*}
	and
	\begin{equation*}
		\| u\|_{\mathcal{H}_{h,0}^{+}} = \left( \int_{I_+} h(u')^2\,dx + \int_{I_+} u^2\,dx \right)^{\frac{1}{2}}.
	\end{equation*}

	\begin{remark}\label{rem_decomposition}
		We introduce the two spaces $\mathcal{H}_{h,0}^{-}$
		and $\mathcal{H}_{h,0}^{+}$ to reduce the compact
		embedding problem with interior degeneracy to two
		compact embedding problems with boundary degeneracy.
		On each subinterval, the boundary condition at the
		nondegenerate endpoint yields uniform boundedness,
		while equicontinuity follows from the Cauchy--Schwarz
		inequality and the assumption that
		$1/h\in L^1(-1,1)$.
		The desired compactness then follows from the
		Arzel\`a--Ascoli theorem.
	\end{remark}
	
	\begin{lemma}\label{theorem3.3}
		The spaces $\mathcal{H}_{h,0}^{-}$ and $\mathcal{H}_{h,0}^{+}$ are compactly embedded in $ L^{2}(-1,0) $ and $ L^{2}(0,1) $, respectively.
	\end{lemma}
	
	\begin{proof}
		We first prove that $\mathcal{H}_{h,0}^{-}$ is compactly embedded in $ L^{2}(-1,0) $.
		It is evident that for a bounded set $\{ \phi_{n}\}_{n \in \mathbb{N_+}} \subset \mathcal{H}_{h,0}^{-}$ and any $\delta \in (-1,0)$, the following inequality holds:
		$$
		\min\{1,T_{1}\}
		\left(\int_{-1}^{\delta}(\phi_n')^2\,dx +\int_{-1}^{\delta}\phi_n^2\,dx\right)^{\frac{1}{2}}
		\le
		\left(\int_{-1}^{\delta}h(\phi_n')^2\,dx +\int_{-1}^{\delta}\phi_n^2\,dx\right)^{\frac{1}{2}},
		$$
		which implies
		$$
		\Vert \phi_{n} \Vert_{{H}^{1}(-1, \delta)} \le  T_{2}\Vert\phi_n\Vert_{\mathcal H_{h,0}^-},
		$$
		where $ T_{1}=\inf  \limits_{x \in [-1, \delta]} h^{\frac{1}{2}}(x)$ and $ T_{2}=(\min\{1,T_{1}\})^{-1}$. Then, together with the classical Sobolev Embedding Theorem, for $ \delta \in (-1,0) $, we have
		$$
		C\Vert \phi_{n} \Vert_{C^{0,\frac{1}{2}}[-1,\delta]} \le \Vert \phi_{n} \Vert_{{H}^{1}(-1, \delta)} \le T_{2}\Vert\phi_n\Vert_{\mathcal H_{h,0}^-}.
		$$
		
		Next, by the Cauchy--Schwarz inequality, for $-1\leq x_1<x_2\leq0$, we have
		\begin{equation}\label{03.24.2}
			\begin{split}
				|\phi_{n}(x_2)-\phi_{n}(x_1)|
				&= \left|\int_{x_{1}}^{x_{2}}\phi_{n}'(x)\,dx\right|
				\le \int_{x_{1}}^{x_{2}}h^{-\frac{1}{2}}(x)h^{\frac{1}{2}}(x)|\phi_{n}'(x)|\,dx\\
				&\le \Vert h^{-\frac{1}{2}} \Vert_{L^{2}(x_1,x_2)} \Vert h^{\frac{1}{2}}\phi_{n}' \Vert_{L^{2}(x_{1},x_{2})}.
			\end{split}
		\end{equation}
		
		On the one hand, for each $x_2\in [-1,0]$, we have
		\begin{equation*}
			\begin{split}
				|\phi_n(x_2)|
				&= |\phi_n(x_2)-\phi_n(-1)|
				\le \|h^{-\frac{1}{2}}\|_{L^2(-1,1)}\|h^\frac{1}{2}\phi_n'\|_{L^2(-1,0)}\\
				&\le \|h^{-\frac{1}{2}}\|_{L^2(-1,1)}\|\phi_n\|_{\mathcal{H}_{h,0}^-}<C
			\end{split}
		\end{equation*}
		for all $n\in\mathbb{N_+}$. Thus $\{\phi_n\}_{n\in\mathbb{N_+}}\subset C[-1,0]$ is uniformly bounded.
		
		On the other hand, by \eqref{03.24.2} and the absolute continuity of the integral, for any $\epsilon>0$, there exists $\eta>0$ such that
		\begin{equation*}
			\|h^{-\frac{1}{2}}\|_{L^2(x_1,x_2)}<\epsilon
		\end{equation*}
		for all $-1\leq x_1<x_2\leq0$ with $x_2-x_1<\eta$, and
		\begin{equation*}
			|\phi_n(x_2)-\phi_n(x_1)|
			\le \|h^{-\frac{1}{2}}\|_{L^2(x_1,x_2)}\|\phi_n\|_{\mathcal{H}_{h,0}^-}
			<C\epsilon.
		\end{equation*}
		Hence the bounded set $\{ \phi_{n}\}_{n \in \mathbb{N_+}} \subset C[-1,0]$ is equicontinuous. By the Arzel\`a--Ascoli Theorem, there exist a function $\phi \in C[-1,0]$ and a convergent subsequence of $\{ \phi_{n} \}_{n \in \mathbb{N_+}}$, still denoted by itself, such that
		$$
		\phi_{n} \rightarrow \phi \quad \mbox{in } C[-1,0],\quad n \rightarrow \infty.
		$$
		Then we also have
		$$
		\phi_{n} \rightarrow \phi \quad \mbox{in } L^{2}(-1,0),\quad n \rightarrow \infty.
		$$
		Therefore, $\mathcal{H}_{h,0}^{-}$ is compactly embedded in $ L^{2}(-1,0) $.
		
		Similarly, the same proof shows that $\mathcal{H}_{h,0}^{+}$ is compactly embedded in $ L^{2}(0,1) $.
	\end{proof}
	
	\begin{theorem}\label{theorem3.4}
		The space $\mathcal{H}_{h,0}$ is compactly embedded in $ L^{2}(-1,1)$.
	\end{theorem}
	
	\begin{proof}
		Consider $\{\omega_{n}\}_{n \in \mathbb{N_+}} \subseteq \mathcal{H}_{h,0}$ satisfying
		$$
		\Vert \omega_{n} \Vert_{\mathcal{H}_{h,0}} \le C,\quad n\in \mathbb{N_+}.
		$$
		Let $u_{n}= \omega_{n}|_{(-1,0)}$ and $v_{n}= \omega_{n}|_{(0,1)}$. Then $u_{n} \in \mathcal{H}_{h,0}^{-}$ and $v_{n} \in \mathcal{H}_{h,0}^{+}$.
		By Lemma \ref{theorem3.3}, $\mathcal{H}_{h,0}^{-}$ is compactly embedded in $ L^{2}(-1,0) $ and $\mathcal{H}_{h,0}^{+}$ is compactly embedded in $ L^{2}(0,1) $. Therefore, we can choose $u_0\in L^2(-1,0)$,
		$v_0\in L^2(0,1)$, and a subsequence of
		$\{\omega_n\}_{n\in\mathbb N_+}$, still denoted by
		$\{\omega_n\}_{n\in\mathbb N_+}$, such that
		$$
		u_{n} \rightarrow u_{0}\quad\mbox{in }L^{2}(-1,0),\quad n \rightarrow \infty,
		$$
		and
		$$
		v_{n} \rightarrow v_{0}\quad\mbox{in }L^{2}(0,1),\quad n \rightarrow \infty.
		$$
		Now define $\omega_0\in L^2(-1,1)$ by
		$$
		\omega_{0}(x) = \begin{cases}
			v_{0}(x), & x \in (0,1),\\
			u_{0}(x), & x \in (-1,0).
		\end{cases}
		$$
		Then
		$$
		\Vert \omega_{n}-\omega_{0} \Vert_{L^{2}(-1,1)}
		\le \Vert v_{n}-v_{0} \Vert_{L^{2}(0,1)} +\Vert u_{n}-u_{0} \Vert_{L^{2}(-1,0)} \rightarrow 0,\quad n \rightarrow \infty.
		$$
		This shows that $\mathcal{H}_{h,0}$ is compactly embedded in $ L^{2}(-1,1)$.
	\end{proof}
	
	\section{Existence and characterization of eigenvalues}
	
	In this section, inspired by
	\cite{Evans2022,Gilbarg1977,hussaini1983spectral,
		Kong2004,Niessen1992}, we establish the existence
	of a positive discrete spectrum for the operator $L$
	introduced in Section 1.
	
	Define the domain of the operator $L$ by
	\[
	D(L):=
	\left\{
	u\in\mathcal H_{h,0}\;\middle|\;
	\exists\, f\in L^2(-1,1)\ \text{such that }\
	a(u,v)=(f,v)_{L^2(-1,1)}
	\ \text{for all }v\in\mathcal H_{h,0}
	\right\}.
	\]
	
	Taking $v\in C_c^\infty(-1,1)$, we obtain
	\[
	(hu')'=Vu-f
	\]
	in the sense of distributions. Thus $f$ is uniquely
	determined by $u$ and we set $Lu=f$.
	Since $h$ and $V$ are bounded, it follows that
	$hu'\in H^1(-1,1)$.
	
	Theorem~\ref{theorem2.7} guarantees that for each
	$f\in L^2(-1,1)$, there exists a unique $u\in D(L)$
	such that $Lu=f$, implying that the inverse operator
	\[
	S:=L^{-1}:L^2(-1,1)\to L^2(-1,1),
	\qquad f\mapsto u,
	\]
	is well-defined.
	
	\begin{lemma}\label{lemma4.1}
		The linear operator $S$ is positive, compact, and self-adjoint on $L^2(-1,1)$.
	\end{lemma}
	
	\begin{proof}
		Firstly, for any $f$, $g \in L^{2} (-1,1)$, we have
		$$
		(Sf,g)_{L^{2} (-1,1)}=(u,g)_{L^{2} (-1,1)}=a(u,v)=(f,v)_{L^{2} (-1,1)}=(f,Sg)_{L^{2} (-1,1)},
		$$
		where $u$ and $v$ are the solutions of problem \eqref{equation1.2} corresponding to $f$ and $g$, respectively. Thus $S$ is symmetric.
		
		Next, for any $f \in L^{2} (-1,1)$, we have
		\begin{equation*}
			\begin{split}
				a(u,u)&=(Sf,f)_{L^{2} (-1,1)}=(f,u)_{L^{2} (-1,1)} \\
				&\le \Vert f \Vert_{L^{2}(-1,1)} \Vert u \Vert_{L^{2}(-1,1)} \le \Vert f \Vert_{L^{2}(-1,1)} \Vert u \Vert_{\mathcal{H}_{h,0} }.
			\end{split}
		\end{equation*}
		Also,
		$$
		\min\{1,d\}\Vert u \Vert_{\mathcal{H}_{h,0} }^{2}
		\le \int_{-1}^{1}hu'u'\,dx + \int_{-1}^{1}d\,u^{2}\,dx
		\le a(u,u),
		$$
		which implies that $S$ is positive and
		$$
		\Vert u \Vert_{\mathcal{H}_{h,0}} \le C\Vert f \Vert_{L^{2}(-1,1)},
		$$
		where $d$ is the lower bound of $V \in \mathcal{V}$ defined in Section 1, and $C=\min\{1,d\}^{-1}$. Hence
		$$
		\Vert Sf \Vert_{L^{2}(-1,1)}=\Vert u\Vert_{L^{2}(-1,1)} \le  \Vert u \Vert_{\mathcal{H}_{h,0}} \le  C\Vert f \Vert_{L^{2}(-1,1)},
		$$
		which means that $S$ is a bounded operator on $L^{2}(-1,1)$.
		It follows that $S$ is self-adjoint. Furthermore, $\ker S=\{0\}$ since $LSf=f$ for all $f\in L^2(-1,1)$.
		
		From Theorem \ref{theorem3.4}, $\mathcal{H}_{h,0}$ is compactly embedded into $ L^{2}(-1,1)$. Therefore, $S$ defines a compact operator from $L^2(-1,1)$ into itself. This completes the proof.
	\end{proof}

	Since $S$ is self-adjoint and injective,
	$D(L)=\operatorname{Ran} S$ is dense in $L^2(-1,1)$
	and $L=S^{-1}$ is self-adjoint.
	Furthermore, $L$ has compact resolvent since
	$L^{-1}$ is compact.
	
	\begin{theorem}
		Let $S$ and $L$ be defined as above. For the eigenvalues of $L$, denoted by $\lambda_{k}$ with $k \in \mathbb{N_+}$, where eigenvalues are repeated according to multiplicity, the following properties hold:
		\begin{itemize}
			\item[$(1)$] Each eigenvalue $\lambda_{k}$ is a   positive real number for all $k \in \mathbb N_+$.
			\item[$(2)$] After rearrangement, the eigenvalues satisfy
			$$0 < \lambda_{1} \le \lambda_{2} \le \lambda_{3} \le \cdots,$$
			and
			$$\lambda_{k} \rightarrow \infty \quad \mbox{as } k \rightarrow \infty.$$
			\item[$(3)$] There exists an orthonormal basis  $ \{\phi_{k}\}_{k \in {\mathbb{N_+}}}  \text{ of } L^{2} (-1,1)$ such that for each $k\in\mathbb{N_+}$, the corresponding eigenfunction  $ \phi_{k} \in \mathcal{H}_{h,0}$ satisfies
			$$
			\begin{cases}
				L\phi_{k}=\lambda_{k}\phi_{k}, \quad \text{a.e. in }(-1,1),\\
				\phi_{k}(-1)=\phi_{k}(1)=0.
			\end{cases}
			$$
		\end{itemize}
	\end{theorem}
	
	\begin{proof}
		Let $\eta_{k}$ and $\psi_{k}$ denote the $k$-th eigenvalue and eigenvector of $S$, respectively. By Lemma \ref{lemma4.1}, $S: L^2(-1,1) \rightarrow L^{2}(-1,1)$ is self-adjoint and compact. By the spectral theorem for compact self-adjoint operators on a Hilbert space (see \cite{Evans2022}), the eigenvalues $\eta_{k}$ of $S$ are positive real numbers, and there exists a countable orthonormal basis of $L^{2}(-1,1)$ consisting of eigenvectors $\psi_{k}$ satisfying
		$$
		S\psi_k=\eta_k\psi_k\quad\text{in }L^2(-1,1)
		$$
		for $k \in \mathbb{N_+}$.
		Furthermore, after rearrangement, we have
		$$
		\eta_{1} \geq \eta_{2} \geq \eta_{3} \geq \cdots > 0,
		$$
		and
		$$
		\eta_{k} \rightarrow 0 \quad \mbox{as } k \rightarrow \infty.
		$$
		Since $\eta_k>0$, $\psi_k=\eta_k^{-1}S\psi_k\in D(L)$. Hence
		$$L\psi_k=\eta_k^{-1}\psi_k.$$
		Conversely, if $L\phi=\lambda\phi$ and $\phi\ne0$, then $\phi=\lambda S\phi$ and so $S\phi=\lambda^{-1}\phi$. We may therefore take $\lambda_{k}=\eta_{k}^{-1}$ and  $\phi_{k}=\psi_{k}$, where $k \in \mathbb{N_+}$. Consequently, the theorem is proved.
	\end{proof}
	
	\begin{theorem}\label{theorem4.3}
		Under the above assumptions, we have:
		\begin{itemize}
			\item[$(i)$] The principal eigenvalue is given by
			$$
			\lambda_{1}
			=
			\min_{u \in \mathcal{H}_{h,0},\, u \neq 0}
			\frac{a(u,u)}{\Vert u \Vert_{L^{2}(-1,1)}^{2}}.
			$$
			\item[$(ii)$] For each $k \in \mathbb{N_+}$, the $k$-th eigenvalue is given by
			$$
			\lambda_{k}
			=
			\min\left\{
			a(u,u)\;\middle|\;
			u \in \mathcal{H}_{h,0},\ u\perp V_{k-1},\ \|u\|_{L^2(-1,1)}=1
			\right\},
			$$
			where $V_0=\{0\}$, $V_{k-1}=\operatorname{span}\{\phi_1,\ldots,\phi_{k-1}\}$ for $k\geq2$, and orthogonality is taken in $L^2(-1,1)$.
			\item[$(iii)$] Each eigenvalue $\lambda_{k}$ for $k \in \mathbb{N_+}$ is simple.
		\end{itemize}
	\end{theorem}
	
	\begin{proof}
		We first prove (i).
		As the set $ \{\phi_{k}\}_{k \in \mathbb{N_+}}$ forms an orthonormal basis in $ L^{2}(-1,1)$, we may express any $ u \in \mathcal{H}_{h,0}$ with $\Vert u \Vert_{L^{2}(-1,1)}=1$ as
		\begin{equation}\label{03.24.3}
			u=\sum\limits^\infty_{k=1} b_{k}\phi_{k},
		\end{equation}
		where $b_{k}=(u,\phi_{k})_{L^{2}(-1,1)}$ and $\sum\limits^\infty_{k=1}b_{k}^{2}=1$.
		
		It is obvious from the definition of $a(\cdot,\cdot)$ that it serves as an inner product on $\mathcal{H}_{h,0}$. By the boundedness and coercivity of $a$, the corresponding norm is equivalent to that of $\mathcal H_{h,0}$. Moreover,
		$$
		a\left(\dfrac{\phi_{k}}{\sqrt{\lambda_{k}}},\dfrac{\phi_{k}}{\sqrt{\lambda_{k}}}\right)
		=\lambda_{k}\left\Vert\dfrac{\phi_{k}}{\sqrt{\lambda_{k}}}\right\Vert^{2}_{L^2(-1,1)}=1,
		$$
		and for $k \neq l$,
		$$
		a\left(\dfrac{\phi_{k}}{\sqrt{\lambda_{k}}},\dfrac{\phi_{l}}{\sqrt{\lambda_{l}}}\right)
		=\lambda_{k}\left(\dfrac{\phi_{k}}{\sqrt{\lambda_{k}}},\dfrac{\phi_{l}}{\sqrt{\lambda_{l}}}\right)_{L^2(-1,1)}=0.
		$$
		Suppose that $v\in\mathcal H_{h,0}$ is orthogonal to all the $\phi_k/\sqrt{\lambda_k}$ with respect to $a$. Then
		\[
		0=a\left(v,\frac{\phi_k}{\sqrt{\lambda_k}}\right)
		=\sqrt{\lambda_k}\,(v,\phi_k)_{L^2(-1,1)}
		\quad\text{for all }k\geq1.
		\]
		Since the $\phi_k$ form an orthonormal basis of $L^2(-1,1)$, it follows that $v=0$.
		Hence $\left\{\frac{\phi_k}{\sqrt{\lambda_k}}\right\}_{k\in\mathbb{N_+}}$ is an orthonormal basis of $\mathcal{H}_{h,0}$ with respect to $a(\cdot,\cdot)$, and we may write
		\begin{equation}\label{03.24.4}
			u=\sum\limits^\infty_{k=1}c_{k}\dfrac{\phi_{k}}{\sqrt{\lambda_{k}}},
		\end{equation}
		where $c_{k}=a\left(u,\frac{\phi_{k}}{\sqrt{\lambda_{k}}}\right)$.
		
		Furthermore,
		$$
		\min\{1,d\}\Vert u \Vert_{\mathcal{H}_{h,0} }^{2} \le a(u,u)
		\le \max\{1,D\}\Vert u \Vert_{\mathcal{H}_{h,0} }^{2},
		$$
		which ensures the convergence of the series \eqref{03.24.4} in $\mathcal{H}_{h,0}$. From \eqref{03.24.3} and \eqref{03.24.4}, we obtain $c_{k}=\sqrt{\lambda_k}\,b_k$, thereby ensuring that  $u=\sum\limits^\infty_{k=1} b_{k}\phi_{k}$  also converges within  $\mathcal{H}_{h,0}$. Therefore,
		$$
		a(u,u)=\sum\limits^\infty_{k=1}b_{k}^{2}\lambda_{k} \geq \lambda_{1},
		$$
		with equality when $u=\phi_{1}$. This proves (i).
		
		We next prove (ii).
		For $k=2$, let $u \in \mathcal{H}_{h,0}$ satisfy $u \perp V_{1}=\mathrm{span}\{\phi_{1}\}$ and $\Vert u \Vert_{L^{2}(-1,1)}=1$. Then
		$$ u=\sum\limits^\infty_{k=1}(u,\phi_{k})\phi_{k}=\sum\limits^\infty_{k=2}(u,\phi_{k})\phi_{k}=\sum\limits^\infty_{k=2}b_{k}\phi_{k},$$
		where $b_{k}=(u,\phi_{k})$. Consequently,
		$$a(u,u)=a\left(\sum\limits^\infty_{k=2}b_{k}\phi_{k},\sum\limits^\infty_{k=2}b_{k}\phi_{k}\right)=\sum\limits^\infty_{k=2}b_{k}^{2}a(\phi_{k},\phi_{k}) \geq \lambda_{2}\sum\limits^\infty_{k=2}b_{k}^{2}=\lambda_{2},$$
		and equality holds when $u=\phi_{2}$.
		
		We arrive at the same conclusion for $N=3,4,\cdots.$ Let $u\in\mathcal H_{h,0}$ satisfy $u\perp V_{N-1}$ and $\|u\|_{L^2(-1,1)}=1$. Then
		$$ u=\sum\limits^\infty_{k=1}(u,\phi_{k})\phi_{k}=\sum\limits^\infty_{k=N}(u,\phi_{k})\phi_{k}=\sum\limits^\infty_{k=N}b_{k}\phi_{k},$$
		where $b_{k}=(u,\phi_{k})$, $\sum\limits^\infty_{k=N}b_{k}^{2}=1$.
		Consequently, we obtain
$$a(u,u)=a\left(\sum\limits^\infty_{k=N}b_{k}\phi_{k},\sum\limits^\infty_{k=N}b_{k}\phi_{k}\right)=\sum\limits^\infty_{k=N}b_{k}^{2}a(\phi_{k},\phi_{k}) \geq \lambda_{N}\sum\limits^\infty_{k=N}b_{k}^{2}=\lambda_{N},$$
		and this equality holds when $u=\phi_{N}$. This proves (ii).
		
		Finally, we prove (iii).
		Suppose that $u$ and $v$ are two nontrivial linearly independent solutions of problem \eqref{03.24.1} corresponding to the same eigenvalue $\lambda_k$. Then
		\begin{equation}\label{03.24.5}
			-( h ( x ) u'(x) )' + V( x ) u(x) = \lambda_{k} u(x),
		\end{equation}
		and
		\begin{equation}\label{03.24.6}
			-( h ( x ) v'(x) )' + V( x ) v(x) = \lambda_{k} v(x).
		\end{equation}
		Multiplying \eqref{03.24.5} and \eqref{03.24.6} by $v(x)$ and $u(x)$, respectively, we obtain, for a.e. $x\in(-1,1)$,
		\begin{equation}\label{03.24.7}
			-( h ( x ) u'(x) )'v(x) + (V(x)-\lambda_{k}) u(x)v(x) = 0,
		\end{equation}
		and
		\begin{equation}\label{03.24.8}
			-( h ( x ) v'(x) )'u(x) + (V(x)-\lambda_{k}) u(x)v(x) = 0,
		\end{equation}
		where the products are defined almost everywhere. Since $u,v,hu'$ and $hv'$ are absolutely continuous on $[-1,1]$, so is $G=(hu')v-u(hv')$. For a.e. $x\in(-1,1)$ we have
		$$
		G'(x)=(h(x)u'(x))'v(x)-(h(x)v'(x))'u(x).
		$$
		For any $\phi(x) \in C_{0}^{\infty}(-1,1)$, using \eqref{03.24.7} and \eqref{03.24.8}, we obtain
		\begin{align*}
			\int_{-1}^{1}G'(x)\phi(x)\, dx
			&=\int_{-1}^{1}\big((h(x)u'(x))'v(x)-(h(x)v'(x))'u(x)\big)\phi(x)\, dx\\
			&=\int_{-1}^{1}\big((V(x)-\lambda_{k})u(x)v(x)-(V(x)-\lambda_{k})u(x)v(x)\big)\phi(x)\, dx\\
			&=0.
		\end{align*}
		Hence $G'(x)=0$ almost everywhere in $(-1,1)$ in the weak sense, so $G(x)$ is constant on $[-1,1]$.
		
		Since $u(-1)=v(-1)=0$, we have $G(-1)=0$ and hence $G\equiv0$ on $[-1,1]$.
		
		Choose $x_0\in(-1,1)$ such that $v(x_0)\ne0$. Put $c=u(x_0)/v(x_0)$, $w=u-cv$ and $q=hw'$. Since $G(x_0)=0$, $w(x_0)=q(x_0)=0$. But
		\[
		w'=q/h,\qquad q'=(V-\lambda_k)w\quad\text{a.e. in }(-1,1).
		\]
		Since $1/h$ and $V-\lambda_k$ belong to $L^1(-1,1)$, Gronwall's inequality on either side of $x_0$ gives $w=q=0$ on $[-1,1]$. Thus $u=cv$, a contradiction.
		Therefore, each eigenvalue $\lambda_{k}$ is simple, where $k \in \mathbb{N_+}$.
	\end{proof}
	
	\section{Existence and characterization of the minimizer}
	In this section, we introduce a perturbed potential function, calculate the derivative of the fundamental gap, and prove that the optimal potential attains either its lower bound $d$ or upper bound $D$ almost everywhere. Our approach is inspired by the methods in \cite{Andrews2011,Ashbaugh1991,Kato2013,Sun2022}.
	
	The following is our first main result, which states that the optimal potential function exists within the admissible set $\mathcal{V}$.
	
	\begin{theorem}
		Let $\lambda_{i}(V)$ denote the $i$-th eigenvalue of \eqref{03.24.1} with potential $V\in\mathcal V$, $i=1,2$. Then there exists $V_{0}\in \mathcal{V}$ such that
		$$
		\Gamma(V_{0})=\inf\limits_{V \in \mathcal{V}}\Gamma(V),
		$$
		where $\mathcal{V}$ is defined in Assumption \ref{V} and $\Gamma(V)=\lambda_{2}(V)-\lambda_{1}(V)$ for $V \in \mathcal{V}$.
	\end{theorem}
	
	\begin{proof}
		By the definition of the infimum, there exists a sequence $\{V_{n}\}_{n \in \mathbb{N_+}} \subset \mathcal{V}$ such that
		\begin{equation*}
			\Gamma(V_{n}) \rightarrow \inf\limits_{V \in \mathcal{V}}\Gamma(V).
		\end{equation*}
		It follows from Theorem~\ref{theorem4.3} that, for $i=1,2$,
		\begin{equation}\label{minmaxFirstTwo}
			\lambda_i(V)=\min_{\substack{E\subset\mathcal H_{h,0}\\\dim E=i}}
			\ \max_{\substack{u\in E\\\|u\|_{L^2(-1,1)}=1}}a(u,u),
		\end{equation}
		where $a$ is the bilinear form corresponding to $V$.
		Indeed, every such subspace $E$ contains a unit vector orthogonal to the first $i-1$ eigenfunctions. Equality is attained for the span of the first $i$ eigenfunctions. In particular,
		$d\leq\lambda_i(V_n)\leq\lambda_i(D)$, where $D$ denotes the constant potential. We take the eigenfunctions $\phi_i(V_n)$ to be real and orthonormal in $L^2(-1,1)$.
		From Theorem \ref{theorem4.3}, for $V_{n} \in \mathcal{V}$, we have
		$$
		\lambda_{1}(V_{n})
		=
		\min\limits_{u \in \mathcal{H}_{h,0},\, u \neq 0}
		\frac{\int_{-1}^{1}h|u'|^{2}\,dx+\int_{-1}^{1}V_{n}|u|^{2}\,dx}{\int_{-1}^{1}|u|^{2}\,dx}
		\le C,
		$$
		and
		$$
		\lambda_{2}(V_{n})
		=
		\min\limits_{\substack{u \in \mathcal{H}_{h,0},\, u \neq 0\\ (u,\phi_{1}(V_{n}))=0}}
		\frac{\int_{-1}^{1}h|u'|^{2}\,dx+\int_{-1}^{1}V_{n}|u|^{2}\,dx}{\int_{-1}^{1}|u|^{2}\,dx}
		\le C,
		$$
		where $h$ satisfies Assumption \ref{H} and $C>0$ is a constant. Hence, there exist $\lambda_{i,0} \in \mathbb{R}$ and a subsequence $\{V_{n}\}_{n \in \mathbb{N_+}}$, still denoted by itself, such that
		\begin{equation}\label{03.24.9}
			\lambda_{i}(V_{n}) \rightarrow \lambda_{i,0},\qquad i=1, 2.
		\end{equation}
		The set $\mathcal V$ is bounded and weakly$^*$ closed in $L^\infty(-1,1)$. By the Banach--Alaoglu theorem and the separability of $L^1(-1,1)$, there exist $V_0\in\mathcal V$ and a further subsequence, denoted as before, such that
		\begin{equation}\label{03.24.10}
			\begin{split}
				V_n\overset{*}{\rightharpoonup}V_0\  \mbox{in}\  L^{\infty}(-1,1).
			\end{split}
		\end{equation}
		
		Next, consider the norm of the $i$-th normalized eigenfunction $\phi_{i}(V_{n})$ in $\mathcal{H}_{h,0}$:
		\begin{align*}
			\Vert\phi_{i}(V_{n})\Vert^{2}_{\mathcal{H}_{h,0}}
			& \le (\min\{1,d\})^{-1}\lambda_{i}(V_{n})\Vert\phi_{i}(V_{n})\Vert^{2}_{L^{2}(-1,1)}\\
			&=(\min\{1,d\})^{-1}\lambda_{i}(V_{n})\\
			& \le C,\qquad i=1, 2.
		\end{align*}
		Hence, there exist $\phi_{i,0}$ and a common subsequence $\{\phi_{i}(V_{n})\}_{n \in {\mathbb{N_+}}}$ $(i=1, 2)$, still denoted by itself, such that
		\begin{equation}\label{03.24.13}
			\phi_{i}(V_{n}) \rightarrow \phi_{i,0} \ \mbox{weakly in} \ \mathcal{H}_{h,0}.
		\end{equation}
		By Theorem \ref{theorem3.4}, there exists a common subsequence $\{\phi_{i}(V_{n})\}_{n \in {\mathbb{N_+}}}\ (i=1, 2)$, still denoted by itself, such that
		\begin{equation}\label{03.24.11}
			\phi_{i}(V_{n}) \rightarrow \phi_{i,0} \ \mbox{strongly in} \ L^{2}(-1,1).
		\end{equation}
		In particular, $\phi_{1,0}$ and $\phi_{2,0}$
		are orthonormal in $L^2(-1,1)$.
		
		For $i=1$, from \eqref{03.24.1}, we obtain
		\begin{equation}\label{03.24.12}
			\begin{split}
				\int_{-1}^{1}h\phi'_{1}(V_{n})\psi'dx + \int_{-1}^{1}V_{n}\phi_{1}(V_{n})\psi dx=\lambda_{1}(V_{n})\int_{-1}^{1}\phi_{1}(V_{n})\psi dx,
			\end{split}
		\end{equation}
		for all $\psi \in \mathcal{H}_{h,0}$. For $i=1,2$, $\phi_i(V_n)\psi\to\phi_{i,0}\psi$ in $L^1(-1,1)$ by \eqref{03.24.11} and the Cauchy--Schwarz inequality. Hence
		\[
		\begin{aligned}
			\int_{-1}^1 V_n\phi_i(V_n)\psi\,dx
			&\longrightarrow\int_{-1}^1 V_0\phi_{i,0}\psi\,dx
		\end{aligned}
		\]
		by \eqref{03.24.10} and the bound $\|V_n\|_\infty\leq D$. Letting $n\to\infty$ in \eqref{03.24.12} and using
		\eqref{03.24.9}, \eqref{03.24.10},
		\eqref{03.24.13} and \eqref{03.24.11},
		we obtain
		\begin{equation*}
			\begin{split}
				\int_{-1}^{1}h\phi'_{1,0}\psi'dx + \int_{-1}^{1}V_{0}\phi_{1,0}\psi dx=\lambda_{1,0}\int_{-1}^{1}\phi_{1,0}\psi dx,
			\end{split}
		\end{equation*}
		which implies that $\lambda_{1,0}$ is an eigenvalue of problem $(1.1)$ for $V_{0} \in \mathcal{V}$. It follows that $\lambda_{1,0}\geq\lambda_1(V_0)$. Conversely, taking a normalized first eigenfunction $v$ for $V_0$ as a trial function, we have
		\[
		\lambda_1(V_n)\leq
		\lambda_1(V_0)+\int_{-1}^1(V_n-V_0)v^2\,dx
		\longrightarrow\lambda_1(V_0).
		\]
		Hence $\lambda_{1,0}=\lambda_1(V_0)$. Choosing the sign of $\phi_1(V_0)$ suitably, we have
		$$
		\phi_{1,0}=\phi_{1}(V_{0}),\ \lambda_{1,0}=\lambda_{1}(V_{0}).
		$$
		
		For $i=2$, using the same approach, we can observe that $\lambda_{2,0}$ is an eigenvalue of problem \eqref{03.24.1} for $V_{0} \in \mathcal{V}$. Since $(\phi_{2,0},\phi_{1,0})_{L^2(-1,1)}=0$, Theorem~\ref{theorem4.3} gives $\lambda_{2,0}\geq\lambda_2(V_0)$.
		Hence, by \eqref{03.24.9} and the choice of $\{V_n\}$,
		\[
		\inf_{V\in\mathcal V}\Gamma(V)
		\leq \Gamma(V_0)
		\leq \lambda_{2,0}-\lambda_{1,0}
		=\lim_{n\to\infty}\Gamma(V_n)
		=\inf_{V\in\mathcal V}\Gamma(V).
		\]
		It follows that $\lambda_{2,0}=\lambda_2(V_0)$.
		Since $\lambda_2(V_0)$ is simple, we may choose
		the sign of $\phi_2(V_0)$ so that
		$$
		\phi_{2,0}=\phi_{2}(V_{0}),\ \lambda_{2,0}=\lambda_{2}(V_{0}).
		$$
		Therefore, there exists $V_{0} \in \mathcal{V}$ such that
		\begin{equation*}
			\Gamma(V_{0})=\lambda_{2}(V_{0})-\lambda_{1}(V_{0})= \lambda_{2,0}-\lambda_{1,0} =\inf\limits_{V \in \mathcal{V}}\Gamma(V).\qedhere
		\end{equation*}
	\end{proof}

	We now present our second main result, which gives a necessary condition for a potential to minimize the fundamental gap on $\mathcal{V}$.
	
	\begin{theorem}\label{theorem7}
		Let $V_0$ be any minimizer of $\Gamma$ on $\mathcal V$. For $i=1,2$ let $\phi_{i,0}$ be a real eigenfunction corresponding to $\lambda_{i,0}=\lambda_i(V_0)$, normalized by $\|\phi_{i,0}\|_{L^2(-1,1)}=1$. Then we have
		\begin{itemize}
			\item[$(i)$] There exists a subset $H \subset (-1,1)$ such that $|\phi_{2,0}(x)|\geq|\phi_{1,0}(x)|$ on $H$, with $|H|>0$ and $|H^{c}|>0$.
			\item[$(ii)$] Define the set $S = \{x\in (-1,1) \mid |\phi_{2,0}(x)| \geq |\phi_{1,0}(x)|\}$ with $|S|>0$ and $|S^{c}|>0$. Then, we have
			$$V_{0}(x) = \begin{cases}
				d, & \mbox{a.e. on } S,\\
				D, & \mbox{a.e. on } (-1,1)\setminus S.
			\end{cases}$$
		\end{itemize}
	\end{theorem}
	
	To establish Theorem \ref{theorem7}, we require the following lemma regarding the derivative of the fundamental gap.
	
	\begin{lemma}\label{theorem5.2}
		Consider the boundary-value problem
		\begin{equation}\label{equation5.1}
			\begin{cases}
				-( h (x) u'(t,x) )' + V(t,x) u(t,x) = \lambda(t)u(t,x), & x \in (-1,1),\\
				u(t,x) = 0, & x \in \{-1,1\},
			\end{cases}
		\end{equation}
		where $t \in (-k,k)$, $k>0$, $\lambda(t)$ denotes an eigenvalue of \eqref{equation5.1}, $h(x)$ satisfies Assumption \ref{H}, $V(t,x)=V(x)+tP(x)$,
		$P(x)$ is a bounded measurable real-valued function, and $V\in\mathcal V$. Choose $k$ so that $k\|P\|_\infty<d/2$. Then $d/2\leq V(t,x)\leq D+d/2$ a.e. for $|t|<k$. Thus the results of Sections~2--4 and \eqref{minmaxFirstTwo} apply with these bounds. For this family we have
		$$
		\left.\dfrac{d \Gamma (V(t,x))}{dt}\right|_{t=0}=\int_{-1}^{1}P(x)(|\phi_{2}(x)|^{2}-|\phi_{1}(x)|^{2})\,dx,
		$$
		where $\Gamma(V(t,x))=\lambda_{2}(t)-\lambda_{1}(t)$, and $\phi_{i}(x)$ $(i=1, 2)$ denotes the $i$-th normalized eigenfunction for $V(x)$.
	\end{lemma}
	
	\begin{proof}
		We prove this lemma in several steps.

		{\bf Step 1:}
		Let $\phi_i(t,\cdot)$ be a normalized eigenfunction
		corresponding to $\lambda_i(t)$, $i=1,2$.
		It follows from \eqref{minmaxFirstTwo} that
		\begin{equation}\label{lipschitzEigen}
			|\lambda_i(s)-\lambda_i(t)|
			\leq |s-t|\|P\|_{L^\infty(-1,1)},
			\qquad s,t\in(-k,k).
		\end{equation}
		In particular,
		\begin{equation*}
			\lambda_i(t)\leq\lambda_i(0)+k\|P\|_{L^\infty(-1,1)}
			\leq C,\qquad i=1,2.
		\end{equation*}
		Consequently,
		\begin{equation}\label{03.25.1}
			\begin{split}
				\Vert \phi_{i}(t,x) \Vert_{\mathcal{H}_{h,0}}^{2}
				&\le(\min\{1,d/2\})^{-1}\left(\int_{-1}^{1} h ( x ) ((\phi_{i}(t,x) )')^{2}dx + \int_{-1}^{1}V(t,x) \phi^2_{i}(t,x)dx\right)\\
				&=(\min\{1,d/2\})^{-1}\lambda_{i}(t)\Vert \phi_{i}(t,x) \Vert_{L^{2}(-1,1)}^{2}\\
				&=(\min\{1,d/2\})^{-1}\lambda_{i}(t)\le C,
			\end{split}
		\end{equation}
		for all $t \in (-k,k)$ and $i=1,2$.
		
		{\bf Step 2:}
		For simplicity, we denote $\phi_{i}(t):=\phi_{i}(t,x)$, where $t\in (-k,k)$, $x \in (-1,1)$ and $i=1,2$. Fix $t\in(-k,k)$ and choose the signs of $\phi_i(s)$ so that $(\phi_i(s),\phi_i(t))_{L^2(-1,1)}\geq0$ for $s$ near $t$. Consider a sequence $\{d_{n}\}_{n \in \mathbb{N_+}}$ such that $d_{n} \rightarrow t \in (-k,k) \  \text{as}\  n \rightarrow \infty $. By \eqref{lipschitzEigen},
		\begin{equation}\label{03.25.2}
			\lambda_{i}(d_{n}) \rightarrow \widetilde{\lambda}_{i}=\lambda_i(t),\qquad i=1,2.
		\end{equation}
		Besides that, by inequality \eqref{03.25.1}, we can select a subsequence from $\{d_n\}_{n \in \mathbb{N_+}}$, which we shall still refer to as $\{d_n\}_{n \in \mathbb{N_+}}$, and introduce $\widetilde{\phi}_{i}\in \mathcal{H}_{h,0}$ such that
		$$
		\phi_{i}(d_{n}) \rightarrow \widetilde{\phi}_{i} \ \text{weakly in }  \mathcal{H}_{h,0}, \qquad i=1,2.
		$$
		By Theorem \ref{theorem3.4},
		$$
		\phi_{i}(d_{n}) \rightarrow \widetilde{\phi}_{i} \ \text{strongly in } L^{2}(-1,1), \qquad i=1, 2,
		$$
		where $\Vert \widetilde{\phi}_{i} \Vert_{L^{2}(-1,1)}=1$. Hence, there exists a subsequence of $\{\phi_{i}(d_{n})\}_{n \in \mathbb{N_+}} \subset L^{2}(-1,1)$, which we shall still denote by itself, such that
		\begin{equation}\label{03.25.3}
			\phi_{i}(d_{n}) \rightarrow \widetilde{\phi}_{i} \mbox{ a.e.}, \qquad i=1,2.
		\end{equation}
		Let $\widehat{V}(t):=V(t,x)$. For $d_{n} \in (-k,k)$, we have
		\begin{equation}\label{03.25.4}
			\begin{cases}
				-( h\phi_{i}'(d_{n}) )' + \widehat{V}(d_{n}) \phi_{i}(d_{n}) = \lambda_{i}(d_{n})\phi_{i}(d_{n}), &x \in (-1,1),\\
				\phi_{i}(d_{n}) = 0, &x \in \{-1,1\}.
			\end{cases}
		\end{equation}
		Since $\widehat V(d_n)\to\widehat V(t)$ in $L^\infty(-1,1)$,
		passing to the limit in the weak formulation of
		\eqref{03.25.4} yields
		\begin{equation*}
			\begin{cases}
				-( h\widetilde\phi_{i}' )' + \widehat V(t) \widetilde\phi_{i}= \widetilde\lambda_{i}\widetilde\phi_{i}, &x \in (-1,1),\\
				\widetilde\phi_{i} = 0, &x \in \{-1,1\}.
			\end{cases}
		\end{equation*}
		By Theorem~\ref{theorem4.3}, the eigenvalues are simple. Since $\|\widetilde\phi_i\|_{L^2(-1,1)}=1$ and $(\widetilde\phi_i,\phi_i(t))_{L^2}\geq0$, we have
		$$
		\widetilde\lambda_{1}=\lambda_{1}(t), \qquad \widetilde\phi_{1}=\phi_{1}(t),
		$$
		and
		$$
		\widetilde\lambda_{2}=\lambda_{2}(t), \qquad \widetilde\phi_{2}=\phi_{2}(t).
		$$
		Since this holds for every sequence $\{d_n\}$
		such that $d_n\to t$, it follows that
		$$
		\lambda_{i}(s) \rightarrow \lambda_{i}(t)
		\quad\text{and}\quad
		\phi_i(s)\rightarrow \phi_i(t)\quad\text{in }L^2(-1,1)
		\quad \mbox{as } s \rightarrow t,\qquad i=1,2.
		$$
		
		{\bf Step 3:}
		For $d,r\in(-k,k)$ with $d\ne r$, we have
		$$
		-(h\phi_{i}'(d)-h\phi_{i}'(r))'+\widehat V(d)\phi_{i}(d)-\widehat V(r)\phi_{i}(r)=\lambda_{i}(d)\phi_{i}(d)-\lambda_{i}(r)\phi_{i}(r).
		$$
		Thus
		\begin{equation}\label{03.25.6}
			\begin{array}{lll}
				&&-(h\phi_{i}'(d)-h\phi_{i}'(r))'+(\widehat V(d) -\widehat V(r))\phi_{i}(d)+\widehat V(r)(\phi_{i}(d)-\phi_{i}(r))\\[2mm]
				&=&(\lambda_{i}(d)-\lambda_{i}(r))\phi_{i}(d)+\lambda_{i}(r)(\phi_{i}(d)-\phi_{i}(r)),\qquad i=1, 2.
			\end{array}
		\end{equation}
		
		Multiplying both sides of \eqref{03.25.6} by $\phi_{i}(d)-\phi_{i}(r)$ and integrating over $(-1,1)$, we obtain
		$$
		\begin{array}{lll}
			&&\int_{-1}^{1}h(\phi_{i}'(d)-\phi_{i}'(r))^{2}dx+\int_{-1}^{1}(\widehat V(d)-\widehat V(r))\phi_{i}(d)(\phi_{i}(d)-\phi_{i}(r))dx\\[2mm]
			&&  +\int_{-1}^{1}\widehat V(r)(\phi_{i}(d)-\phi_{i}(r))^{2}dx\\[2mm]
			&=&(\lambda_{i}(d)-\lambda_{i}(r))\int_{-1}^{1}\phi_{i}(d)(\phi_{i}(d)-\phi_{i}(r))dx+\lambda_{i}(r)\int_{-1}^{1}(\phi_{i}(d)-\phi_{i}(r))^{2}dx.
		\end{array}
		$$
		By H\"older's inequality,
		$$
		\begin{array}{lll}
			&&\int_{-1}^{1}h(\phi_{i}'(d)-\phi_{i}'(r))^{2}dx+\int_{-1}^{1}\widehat V(r)(\phi_{i}(d)-\phi_{i}(r))^{2}dx\\[2mm]
			&\le& C\Vert\phi_{i}(d)-\phi_{i}(r)\Vert_{L^{2}(-1,1)}+C\Vert \phi_{i}(d)-\phi_{i}(r)\Vert^{2}_{L^{2}(-1,1)},\qquad i=1, 2.
		\end{array}
		$$
		Hence, if $\phi_{i}(d) \rightarrow \phi_{i}(r)$ in $L^{2}(-1,1)$, then $\phi_{i}(d) \rightarrow \phi_{i}(r)$ in $\mathcal{H}_{h,0}$.
		
		{\bf Step 4:}
		Multiplying both sides of \eqref{03.25.6} by $\phi_{i}(r)$ and integrating over $(-1,1)$, for $i=1,2$, we obtain
		\begin{equation}\label{5.21}
			\begin{array}{lll}
				&&\int_{-1}^{1}h(\phi_{i}'(d)-\phi_{i}'(r))\phi_{i}'(r)dx+\int_{-1}^{1}(\widehat V(d)-\widehat V(r))\phi_{i}(d)\phi_{i}(r)dx\\[2mm]
				&& +\int_{-1}^{1}\widehat V(r)\phi_{i}(r)(\phi_{i}(d)-\phi_{i}(r))dx\\[2mm]
				&=&(\lambda_{i}(d)-\lambda_{i}(r))\int_{-1}^{1}\phi_{i}(d)\phi_{i}(r)dx+ \lambda_{i}(r)\int_{-1}^{1}\phi_{i}(r)(\phi_{i}(d)-\phi_{i}(r))dx.
			\end{array}
		\end{equation}
		Dividing both sides of \eqref{5.21} by $d-r$, we get
		\begin{equation}\label{5.22}
			\begin{array}{lll}
				&&\int_{-1}^{1}h\dfrac{\phi_{i}'(d)-\phi_{i}'(r)}{d-r}\phi_{i}'(r)dx+\int_{-1}^{1}\dfrac{\widehat V(d)-\widehat V(r)}{d-r}\phi_{i}(d)\phi_{i}(r)dx\\[2mm]
				&& +\int_{-1}^{1}\widehat V(r)\phi_{i}(r)\dfrac{\phi_{i}(d)-\phi_{i}(r)}{d-r}dx\\[2mm]
				&=&\dfrac{\lambda_{i}(d)-\lambda_{i}(r)}{d-r}\int_{-1}^{1}\phi_{i}(d)\phi_{i}(r)dx+ \lambda_{i}(r)\int_{-1}^{1}\phi_{i}(r)\dfrac{\phi_{i}(d)-\phi_{i}(r)}{d-r}dx.
			\end{array}
		\end{equation}
		Then, multiplying
		$$
		-( h \phi_{i}'(r) )' + \widehat V(r) \phi_{i}(r) = \lambda_{i}(r)\phi_{i}(r)
		$$
		by $\frac{\phi_{i}(d)-\phi_{i}(r)}{d-r}$ and integrating, we obtain
		\begin{equation}\label{5.23}
			\begin{split}
				&\int_{-1}^{1} h \phi_{i}'(r) \dfrac{\phi'_{i}(d)-\phi'_{i}(r)}{d-r}\,dx
				+ \int_{-1}^{1}\widehat V(r) \phi_{i}(r)\dfrac{\phi_{i}(d)-\phi_{i}(r)}{d-r}\,dx\\
				&= \lambda_{i}(r)\int_{-1}^{1}\phi_{i}(r)\dfrac{\phi_{i}(d)-\phi_{i}(r)}{d-r}\,dx.
			\end{split}
		\end{equation}
		Combining \eqref{5.22} and \eqref{5.23}, we obtain
		$$
		\dfrac{\lambda_{i}(d)-\lambda_{i}(r)}{d-r}\int_{-1}^{1}\phi_{i}(d)\phi_{i}(r)\,dx
		=
		\int_{-1}^{1}\dfrac{\widehat V(d)-\widehat V(r)}{d-r}\phi_{i}(d)\phi_{i}(r)\,dx,\qquad i=1,2.
		$$
		Since $\phi_{i}(d)\to\phi_{i}(r)$ in $L^{2}(-1,1)$ as $d \to r$, it follows from the Cauchy--Schwarz inequality that
		\[
		\int_{-1}^1\phi_i(d)\phi_i(r)\,dx\longrightarrow1,\qquad
		\int_{-1}^1 P\phi_i(d)\phi_i(r)\,dx\longrightarrow
		\int_{-1}^1P|\phi_i(r)|^2\,dx .
		\]
		Since $\widehat V(d)-\widehat V(r)=(d-r)P$, we obtain
		\begin{equation}\label{5.24}
			\begin{split}
				\lambda_{i}'(r)
				&=\lim\limits_{d \rightarrow r}\dfrac{\lambda_{i}(d)-\lambda_{i}(r)}{d-r}\int_{-1}^{1}\phi_{i}(d)\phi_{i}(r)\,dx \\
				&=\lim\limits_{d \rightarrow r}\int_{-1}^{1}\dfrac{\widehat V(d)-\widehat V(r)}{d-r}\phi_{i}(d)\phi_{i}(r)\,dx \\
				&=\int_{-1}^{1}P(x)|\phi_{i}(r,x)|^{2}\,dx,\qquad i=1, 2.
			\end{split}
		\end{equation}
		Therefore,
		\begin{equation*}
			\left.\dfrac{d \Gamma (V(t,x))}{dt}\right|_{t=0}=\int_{-1}^{1}P(x)(|\phi_{2}(x)|^{2}-|\phi_{1}(x)|^{2})dx.\qedhere
		\end{equation*}
	\end{proof}
	\begin{remark}\label{re5.4}
		Lemma~\ref{theorem5.2} is used to characterize an optimal potential $V_0$.
		In the proof of Theorem~\ref{theorem7}, we first use
		\[
		\left.\frac{d}{dt}\Gamma(V_0+tP)\right|_{t=0}=0
		\]
		for perturbations admissible for both positive and negative $t$
		to show that $V_0(x)$ takes only the values $d$ and $D$
		almost everywhere.
		If $d<V_0(x)<D$ on a set $M\subset(-1,1)$ of positive
		measure, the minimality of $V_0$ and the lemma imply that
		$|\phi_{2,0}|=|\phi_{1,0}|$ a.e. on $M$, which
		leads to a contradiction.
		Second, we use the inequality
		\[
		\left.\frac{d}{dt}\Gamma(V_0+tP)\right|_{t=0^+}\geq 0
		\]
		for perturbations admissible for all sufficiently
		small $t>0$ to show that
		\[
		V_0=d \quad \text{a.e. on }
		\{|\phi_{2,0}|\geq|\phi_{1,0}|\}
		\quad \text{and} \quad
		V_0=D \quad \text{a.e. on }
		\{|\phi_{2,0}|<|\phi_{1,0}|\}.
		\]
	\end{remark}
	
	Now, we are ready to prove Theorem \ref{theorem7}.
	
	\begin{proof}[\bf Proof of Theorem \ref{theorem7}]
		We first prove (i).
		By the normalization condition, we have
		\begin{equation}\label{03.25.7}
			\int_{-1}^{1}\left(|\phi_{2,0}(x)|^{2}-|\phi_{1,0}(x)|^{2}\right)dx=0.
		\end{equation}
		By Lemma~\ref{lemma2.3}, the eigenfunctions
		$\phi_{i,0}$ $(i=1,2)$ are continuous on $[-1,1]$.
		Since $h>0$ a.e. on $(-1,1)$ and $1/h,V_0\in L^1(-1,1)$,
		\eqref{03.24.1} is a regular Sturm--Liouville problem
		with separated boundary conditions.
		By Theorem~1.9.2(3) in~\cite{Zettl2021}, we may take
		$\phi_{1,0}>0$ in $(-1,1)$, 
		while $\phi_{2,0}$ has exactly one zero $z$ in $(-1,1)$.
		Put $g=|\phi_{2,0}|^2-|\phi_{1,0}|^2$.
		Since $g(z)=-|\phi_{1,0}(z)|^2<0$, it follows by
		continuity that, for some $\delta>0$,
		\[
		g(x)<0,\qquad x\in(z-\delta,z+\delta)\subset(-1,1).
		\]
		By \eqref{03.25.7}, $g$ is positive on a set of
		positive measure.
		Taking $H=\{x\in(-1,1):g(x)\geq0\}$, we have
		$|H|>0$, $|H^c|>0$ and
		\[
		|\phi_{2,0}(x)|\geq|\phi_{1,0}(x)|
		\qquad \text{for } x\in H.
		\]
		This proves (i).
		
		We next prove (ii).
		First, we prove that the minimizer $V_{0}(x)$ takes only the values $d$ or $D$ almost everywhere on $(-1,1)$. Suppose otherwise that $M=\{x\in(-1,1):d<V_0(x)<D\}$ has positive measure. Thus
		$$
		d < V_{0}(x) < D \qquad \mbox{on } M.
		$$
		Since $M=\bigcup_{n\geq1}\{x:d+1/n<V_0(x)<D-1/n\}$, there exists $n_{0} \in \mathbb{N_+}$ such that
		$$
		M_{n_{0}}
		=
		\left\{
		x \in (-1,1)\;\middle|\;
		d+\frac{1}{n_0}<V_0(x)<D-\frac{1}{n_0}
		\right\}
		$$
		has positive measure. For every measurable set $E\subset M_{n_0}$, $V_0+t\chi_E\in\mathcal V$ for $|t|<1/n_0$. By Lemma~\ref{theorem5.2} and the minimality of $V_0$, we have
		\begin{equation*}
			\begin{split}
				\left.\dfrac{d \Gamma (V_0+t\chi_E)}{dt}\right|_{t=0}
				&=\int_E(|\phi_{2,0}(x)|^{2}-|\phi_{1,0}(x)|^{2})dx=0.
			\end{split}
		\end{equation*}
		
		It follows that $g=0$ a.e. on $M_{n_0}$. In fact, the same argument applies to every $M_n=\{x:d+1/n<V_0(x)<D-1/n\}$. Consequently, $|\phi_{2,0}|=\phi_{1,0}$ a.e. on $M$.
		
		Now define
		$$
		M^{+}=\{x\in M \mid \phi_{2,0}(x)>0\}, \qquad
		M^{-}=\{x\in M \mid \phi_{2,0}(x)<0\}.
		$$
		Since $\phi_{2,0}$ has exactly one zero in $(-1,1)$,
		we have $M=M^+\cup M^-$ up to a set of measure zero.
		Without loss of generality, assume that $M^+$ has
		positive measure.
		Then $\phi_{2,0}(x)=\phi_{1,0}(x)$ almost everywhere
		on $M^+$.
		
		Since $h\phi_{i,0}'\in H^1(-1,1)$ and $1/h$ is of class $C^1$ away from $0$, we have
		$$
		\phi_{1,0},\phi_{2,0}\in H^2((-1,-\delta)\cup(\delta,1)),
		$$
		and
		$$
		\phi_{1,0},\phi_{2,0}\in C^{1,\frac{1}{2}}(-1,-\delta)\cap C^{1,\frac{1}{2}}(\delta,1)
		$$
		for any $\delta \in (0,1)$. 
		Put $w=\phi_{2,0}-\phi_{1,0}$ and $q=hw'$.
		Both $w$ and $q$ are absolutely continuous on $[-1,1]$.
		Since $w=0$ a.e. on $M^+$, we have
		\[
		w'=0 \quad \text{and hence} \quad q=hw'=0
		\quad \text{a.e. on } M^+.
		\]
		Applying the same argument to $q$, we obtain
		\[
		q'=0 \quad \text{a.e. on } M^+.
		\]
		Subtracting the two equations in \eqref{03.24.1} gives
		\begin{equation}\label{equation5.18}
			-q'+V_0w
			=\lambda_{2,0}\phi_{2,0}
			-\lambda_{1,0}\phi_{1,0}.
		\end{equation}
		It follows from \eqref{equation5.18} that
		\[
		0=(\lambda_{2,0}-\lambda_{1,0})\phi_{1,0}
		\quad \text{a.e. on } M^+.
		\]
		Since $\phi_{1,0}>0$ in $(-1,1)$ and $|M^+|>0$,
		we obtain $\lambda_{1,0}=\lambda_{2,0}$, a contradiction.
		Therefore, $M$ must have measure zero, and thus the optimal potential $V_{0}(x)$ coincides with either $d$ or $D$ almost everywhere on $(-1,1)$.
		
		We now show that
		$$
		V_{0}(x)=d \quad \mbox{a.e. on } S=\{x\in(-1,1) \mid |\phi_{2,0}(x)|\geq|\phi_{1,0}(x)|\},
		$$
		and
		$$
		V_{0}(x)=D \quad \mbox{a.e. on } S^c=\{x\in(-1,1)\mid |\phi_{2,0}(x)|<|\phi_{1,0}(x)|\}.
		$$
		Let
		$$
		F=\{x\in (-1,1)\mid V_{0}(x)=d\}.
		$$
		As in the proof for $M^+$, we obtain
		\[
		|\{\phi_{2,0}=\phi_{1,0}\}|=0.
		\]
		Replacing $\phi_{2,0}$ by $-\phi_{2,0}$ gives
		\[
		|\{\phi_{2,0}=-\phi_{1,0}\}|=0.
		\]
		Hence $|\{g=0\}|=0$.
		Suppose that $G=F\cap S^c$ has positive measure. 
		Since $V_{0}(x)=d$ on $G$, for any sufficiently small $t>0$, using Lemma~\ref{theorem5.2}, we obtain
		$$
		0\leq \left.\dfrac{d \Gamma (V_0+t\chi_G)}{dt}\right|_{t=0^+}
		=\int_{G}(|\phi_{2,0}(x)|^{2}-|\phi_{1,0}(x)|^{2})dx< 0,
		$$
		where $V_0+t\chi_G\in\mathcal V$ for $0<t<D-d$. This is a contradiction. 
		Hence $|F\cap S^c|=0$. If $B=F^c\cap\{g>0\}$ had positive
		measure, then $V_0=D$ a.e. on $B$.
		Taking $P=-\chi_B$ in Remark~\ref{re5.4} would give
		\[
		0\leq -\int_B g\,dx<0.
		\]
		Thus $|F^c\cap S|=0$ as well. It follows that
		\begin{equation*}
			V_0=d \quad \text{a.e. on } S,
			\qquad
			V_0=D \quad \text{a.e. on } S^c. \qedhere
		\end{equation*}
		
	\end{proof}
	
	\vspace{3mm}
	
	\noindent{\bf Acknowledgement}
	
	\vspace{2mm}
	
	The authors gratefully acknowledge Dr. Hongli Sun, Chongqing University of Science and Technology, for her helpful discussion during this work.
	
	\vspace{3mm}
	
	\noindent{\bf Conflicts of Interest}
	
	\vspace{2mm}
	
	The authors declare no conflicts of interest.
	
	\vspace{3mm}
	
	\noindent{\bf Data Availability Statement}
	
	\vspace{2mm}

Data sharing is not applicable to this article as no new
data were created or analyzed in this study.

\end{document}